\documentclass[11pt,twoside, reqno]{article}

\usepackage{amssymb}
\usepackage{amsmath}
\usepackage{mathrsfs}
\usepackage{amsthm}
\usepackage{txfonts}
\ifdefined\pdfglyphtounicode
  \pdfglyphtounicode{fIntegraltext}{2A0F}
  \pdfglyphtounicode{fIntegraldisplay}{2A0F}
\fi

\usepackage[colorlinks=true, pdfstartview=FitV, linkcolor=blue, citecolor=blue, urlcolor=blue]{hyperref}

\def\rr{{\mathbb R}}

\def\zz{{\mathbb Z}}

\def\nn{{\mathbb N}}

\def\ls{\lesssim}
\def\r{\right}
\def\lf{\left}
\def\dist{{\rm{\,dist\,}}}

\renewcommand\hat{\widehat}

\newtheorem{theorem}{Theorem}[section]
\newtheorem{lemma}[theorem]{Lemma}

\theoremstyle{definition}
\newtheorem{remark}[theorem]{Remark}

\numberwithin{equation}{section}
\hypersetup{pdfauthor={Xiong Liu and Wenhua Wang},
pdftitle={Sharp Weighted Estimates for the Littlewood--Paley Square Function and Marcinkiewicz Multipliers}}
\begin{document}

\arraycolsep=1pt
\setlength{\abovedisplayskip}{8pt plus 2pt minus 2pt}
\setlength{\belowdisplayskip}{8pt plus 2pt minus 2pt}

\title{\Large\bf Sharp Weighted Estimates for the Littlewood--Paley Square Function and Marcinkiewicz Multipliers
\footnotetext{\hspace{-0.35cm}
{\it 2020 Mathematics Subject Classification}.
{Primary 42B25; Secondary 42B15, 42B20.}
\endgraf{\it Key words and phrases.} Sharp weighted estimate, Littlewood--Paley square function, Marcinkiewicz multiplier, Muckenhoupt weight.
\endgraf This work is supported by the National Natural Science Foundation of China (Grant No. 12601168), the Joint
Innovation Fund Project of Lanzhou Jiaotong University and Beijing Jiaotong University (Grant No. LH2026013),
the China Postdoctoral Science Foundation (Grant No. 2024M754159), and the  Postdoctoral Fellowship Program of CPSF (Grant Nos. GZB20230961, GZC20261666).
}}
\author{Xiong Liu and Wenhua Wang}
\date{  }
\maketitle

\vspace{-0.8cm}

\begin{center}
\begin{minipage}{13cm}\small
{\noindent{\bf Abstract.}
Let $p\in(1,\infty)$ and $p':=p/(p-1)$. In this article, the authors
first investigate the sharpness of the weighted estimate for the
Littlewood--Paley square function $S$ associated with the dyadic
annuli in $\mathbb R$:
$$
\|S\|_{L^p_\omega\to L^p_\omega}\le C_p[\omega]_{A_p}^{\alpha_p},
\qquad \alpha_p=\frac12\frac1{p-1}+\max\left(1,\frac1{p-1}\right).
$$
Moreover, the authors investigate the sharpness of the weighted
estimate for Marcinkiewicz multipliers $T_m$:
$$
\|T_m\|_{L^p_\omega\to L^p_\omega}\le C_{p,m}[\omega]_{A_p}^{\beta_p},
\qquad \beta_p=\frac{p'}2+\max\left(1,\frac1{p-1}\right),
$$
where $\omega\in A_p$ and $C_p$ and $C_{p,m}$ are positive constants
independent of $\omega$. In particular, the authors establish that
both exponents $\alpha_p$ and $\beta_p$ are optimal and hence answer
in the negative Conjectures 5.1 and 5.2 of Lerner
[{\it Math. Res. Lett.}, 26 (2019), 537--556].
}
\end{minipage}
\end{center}


\section{Introduction}\label{s1}
\subsection{Background and Motivation}
\hskip\parindent
The purpose of this article is to investigate the sharp dependence
of the weighted $L^p$ operator norms of the Littlewood--Paley square
function and Marcinkiewicz multipliers on the Muckenhoupt
characteristic $[\omega]_{A_p}$. In particular, we answer two conjectures
posed by Lerner \cite[Conjectures 5.1 and 5.2]{l19}.

For any measurable set $E\subset\rr$ with $0<|E|<\infty$ and any $f\in L^1(E)$, let
$$
\fint_E f(x)\,dx:=\frac1{|E|}\int_E f(x)\,dx.
$$
A measurable function $\omega$ on $\rr$ is called
a \emph{weight} if $\omega$ is non-negative and locally integrable on
$\rr$.
Let $1<p<\infty$ and $p'=p/(p-1)$. A weight $\omega$ on $\rr$
is said to belong to the \emph{Muckenhoupt weight class} $A_p(\rr)$,
denoted by $\omega\in A_p(\rr)$, when $p\in(1,\infty)$, if
$$
[\omega]_{A_p}:=
\sup_{E\subset\rr}
\lf(\fint_E\omega(x)\,dx\r)
\lf(\fint_E[\omega(x)]^{1-p'}\,dx\r)^{p-1}<\infty,
$$
where the supremum is taken over all intervals $E\subset\rr$
(see, for instance, \cite{m72}).
For any measurable set $E\subset\rr$, let $\omega(E):=\int_E \omega(x)\,dx$.
We write $L^r=L^r(\rr)$ for $1\le r\le\infty$. The norm in $L^p_\omega$ and the quasi-norm in
$L^{p,\infty}_\omega$ are defined, respectively, by
$$\|f\|_{L^p_\omega}:=\lf(\int_{\rr}|f(x)|^p \omega(x)\,dx\r)^{\frac1p}$$ and
$$\|f\|_{L^{p,\infty}_\omega}:=\sup_{\lambda>0}\lambda\,\omega\lf(\{x\in\rr:\ |f(x)|>\lambda\}\r)^{1/p}.$$

For any $f\in L^1$ and $\xi\in\rr$, let
$\hat f(\xi):=\int_{\rr}f(x)e^{-2\pi ix\xi}\,dx$.
For $k\in\zz$, set
$$
\Delta_k:=\lf(-2^{k+1},-2^k\r]\cup\lf[2^k,2^{k+1}\r).
$$
Following Lerner \cite{l19}, we define the Littlewood--Paley square function $S$ by
\begin{align}\label{e1.1}
Sf:=\left(\sum_{k\in\zz}\lf|S_{\Delta_k}f\r|^2\right)^{1/2},
\qquad \widehat{S_{\Delta_k}f}=\hat f\mathbf{1}_{\Delta_k},
\end{align}
where $f\in L^2$ and $\mathbf{1}_{E}$ denotes the characteristic function of $E$.
Let $m\in L^\infty$ be locally absolutely continuous on each component
of the interior of $\Delta_k$ for every $k\in\zz$ and satisfy
\begin{align}\label{e1.2}
\sup_{k\in\zz}\int_{\Delta_k}\lf|m'(t)\r|\,dt<\infty.
\end{align}
The Marcinkiewicz multiplier $T_m$ is defined on $L^2$ by
$\widehat{T_m f}=m\hat f$.
Observe that \eqref{e1.2} ensures the existence of one-sided limits at both endpoints of each component.

By Kurtz \cite{k80}, we know that $S$ and $T_m$ are bounded on $L^p_\omega$
for every $\omega\in A_p$. We are interested in the dependence of their operator
norms on $[\omega]_{A_p}$. For the smooth Littlewood--Paley operators considered
in \cite{l11}, the best possible exponent is $\max(\frac1{2},\frac1{p-1})$.
For the square function in \eqref{e1.1}, however, this exponent is already
$\frac3{2}$ when $p=2$ (see \cite[Theorem 1.1]{l19}).

For an operator $T$, let $\xi_p$ be the infimum of all exponents $\xi$ such that
\begin{align}\label{e1.3}
\|T\|_{L^p_\omega\to L^p_\omega}\le C[\omega]_{A_p}^{\xi}
\end{align}
for every $\omega\in A_p$, where $C$ is a positive constant independent of $\omega$.
We call $\xi_p$ the best possible exponent in \eqref{e1.3}.

\goodbreak
Suppose that $\|T\|_{L^q\to L^q}\sim(q-1)^{-\gamma_1}$ as $q\to1^+$
and $\|T\|_{L^q\to L^q}\sim q^{\gamma_2}$ as $q\to\infty$.
From Luque et al. \cite[Theorem 1.2]{lpr15}, we deduce that
\begin{align}\label{e1.4}
\xi_p\ge\max\left(\gamma_2,\frac{\gamma_1}{p-1}\right).
\end{align}

Let $\alpha_p$ be the best possible exponent in \eqref{e1.3}
for $T=S$. For the class of Marcinkiewicz multipliers, let
$\beta_p$ be the infimum of all exponents $\xi$ for which
\eqref{e1.3} holds for every $T_m$ and every $\omega\in A_p$,
where $C=C_{p,m}$ is independent of $\omega$.
In 2019, Lerner \cite[Theorems 1.1 and 1.2]{l19} proved that,
for any $1<p<\infty$,
\begin{align}\label{e1.5}
\max\left(1,\frac32\frac1{p-1}\right)
&\le\alpha_p\le\frac12\frac1{p-1}
+\max\left(1,\frac1{p-1}\right)
\end{align}
and
\begin{align}\label{e1.6}
\frac32\max\left(1,\frac1{p-1}\right)
&\le\beta_p\le\frac{p'}2
+\max\left(1,\frac1{p-1}\right).
\end{align}
In particular, from \eqref{e1.5}, we deduce that, for any $1<p\le2$,
$$\alpha_p=\frac32\frac1{p-1}.$$
However, the exact values of $\alpha_p$ for $2<p<\infty$
and $\beta_p$ for $1<p<\infty$ were left open.

The lower bounds in \eqref{e1.5} and \eqref{e1.6} are motivated
by the sharp unweighted $L^q$ estimates for $S$ and Marcinkiewicz
multipliers obtained by Bourgain \cite{b89} and Tao and Wright
\cite{tw01}, respectively (see also \cite[pp.~539--540]{l19}).
In view of \eqref{e1.4}, Lerner
\cite[Conjectures 5.1 and 5.2]{l19} conjectured that both lower
bounds in \eqref{e1.5} and \eqref{e1.6} are sharp, namely,
for any $1<p<\infty$,
\begin{align}\label{e1.7}
\alpha_p=\max\left(1,\frac32\frac1{p-1}\right)
\quad\mbox{and}\quad
\beta_p=\frac32\max\left(1,\frac1{p-1}\right).
\end{align}

By the sharp extrapolation theorem, Lerner \cite[p.~553]{l19}
pointed out that, to establish his Conjectures 5.1 and 5.2,
it suffices to prove, respectively, that
\begin{align*}
\|S\|_{L^{5/2}_\omega\to L^{5/2}_\omega}
&\le C[\omega]_{A_{5/2}}
\qquad (\omega\in A_{5/2})
\end{align*}
and
\begin{align*}
\|T_m\|_{L^2_\omega\to L^2_\omega}
&\le C_m[\omega]_{A_2}^{3/2}
\qquad (\omega\in A_2).
\end{align*}

Recently, Bakas et al.\
\cite[(8.4) and (8.7)]{bcdfpv24} obtained, by means of
sparse domination, the same upper bounds as those in
\eqref{e1.5} and \eqref{e1.6} for lacunary sets of order one.

\subsection{Main Results and Organization}
\hskip\parindent
In this article, we show that both upper bounds in
\eqref{e1.5} and \eqref{e1.6} are sharp. More precisely,
we prove that, for any $1<p<\infty$,
$$
\alpha_p=\frac12\frac1{p-1}+\max\left(1,\frac1{p-1}\right)
\quad\mbox{and}\quad
\beta_p=\frac{p'}2+\max\left(1,\frac1{p-1}\right).
$$
In particular,
$$
\alpha_{5/2}=\frac43>1
\quad\mbox{and}\quad
\beta_2=2>\frac32,
$$
which disproves Conjectures 5.1 and 5.2 of Lerner
\cite{l19}, respectively.
Our main results are as follows.

\begin{theorem}\label{th1.1}
If $\alpha_p$ is the best possible exponent in
$$
\|S\|_{L^p_\omega\to L^p_\omega}\le C_p[\omega]_{A_p}^{\alpha_p},
$$
then
\begin{align}\label{e1.8}
\alpha_p=\frac12\frac1{p-1}+\max\left(1,\frac1{p-1}\right)
\quad (1<p<\infty).
\end{align}
Moreover, for each $2\le p<\infty$ and all sufficiently large positive integers
$N$ divisible by $3$,
there exist a weight $\omega_N\in A_p$ with $[\omega_N]_{A_p}\sim N$ and a nonzero
bounded function $f_N$ with compact support such that
\begin{align}\label{e1.9}
\lf\|Sf_N\r\|_{L^{p,\infty}_{\omega_N}}
\ge c_p [\omega_N]_{A_p}^{\frac12\frac1{p-1}+1}\|f_N\|_{L^p_{\omega_N}},
\end{align}
where $c_p>0$ is independent of $N$.
\end{theorem}

By using the estimates for finite Riesz products and their partial
products established in Lemma \ref{le2.1}, we construct a weight
$\omega_N\in A_p$ such that $[\omega_N]_{A_p}\sim N$. Moreover, by using the estimates for the weight $\omega_N$,
the orthogonality of trigonometric functions and Plancherel's
theorem, we obtain \eqref{e1.9}, which, together with
\eqref{e1.5}, implies Theorem~\ref{th1.1}.

\begin{theorem}\label{th1.2}
If $\beta_p$ is the best possible exponent in
$$
\|T_m\|_{L^p_\omega\to L^p_\omega}\le C_{p,m}[\omega]_{A_p}^{\beta_p},
$$
then
\begin{align}\label{e1.10}
\beta_p=\frac{p'}2+\max\left(1,\frac1{p-1}\right)
\quad (1<p<\infty).
\end{align}
Moreover, there exists a real-valued even function $m\in C^\infty(\rr)$ satisfying
$0\le m\le1$ and \eqref{e1.2} for which the exponent in \eqref{e1.10} is
best possible for every $1<p<\infty$. For $2\le p<\infty$ and the same
$\omega_N$ and $f_N$ as in Theorem \ref{th1.1}, we have
\begin{align}\label{e1.11}
\lf\|T_m f_N\r\|_{L^{p,\infty}_{\omega_N}}
\ge c_p [\omega_N]_{A_p}^{\frac{p'}2+1}\|f_N\|_{L^p_{\omega_N}},
\end{align}
where $c_p>0$ is independent of $N$. For this same $m$,
\begin{align}\label{e1.12}
\|T_m\|_{L^q\to L^q}\sim\max(q,q')^{3/2}
\quad\mbox{as }q\to1^+\ \mbox{or }q\to\infty,
\end{align}
where $q'=q/(q-1)$ and the implicit constants are independent of $q$.
\end{theorem}

By using the same weight $\omega_N$ and the same function $f_N$ as in
the proof of Theorem \ref{th1.1}, the estimates established in
Lemma \ref{le3.1} and the Fourier inversion formula, we establish
\eqref{e1.11} for the smooth symbol $m$ constructed in
\eqref{e3.5}. Moreover, by using the duality of weighted Lebesgue
spaces and the complex Riesz product in \eqref{e3.7}, we complete
the proof of Theorem \ref{th1.2}.

\begin{remark}\label{re1.1}
\begin{enumerate}
\item[\rm{(i)}] For $1<p\le2$, \eqref{e1.8} was obtained by Lerner \cite[Theorem 1.1]{l19}.
For $2<p<\infty$, by \eqref{e1.8}, we find that
$$
\alpha_p-\max\left(1,\frac32\frac1{p-1}\right)
=\min\left(\frac{p-2}{p-1},\frac1{2(p-1)}\right)>0.
$$
In particular, $\alpha_{5/2}=\frac43$ instead of $1$. By \eqref{e1.9}, the exponent
$\frac43$ is best possible even for the estimate from $L^{5/2}_\omega$ to
$L^{5/2,\infty}_\omega$. This answers \cite[Conjecture 5.1]{l19} in the negative.
\item[\rm{(ii)}] By \eqref{e1.12}, the lower bound in \eqref{e1.4} for the
fixed multiplier in Theorem \ref{th1.2} coincides with the lower bound in
\eqref{e1.6}. From \eqref{e1.10}, we deduce that
\begin{align}\label{e1.13}
\beta_p-\frac32\max\left(1,\frac1{p-1}\right)
=\frac12\min\left(1,\frac1{p-1}\right)>0
\quad (1<p<\infty).
\end{align}
In particular, $\beta_2=2$ instead of $\frac32$. This answers
\cite[Conjecture 5.2]{l19} in the negative. Moreover, by Theorem~\ref{th1.2},  we find that the strict inequality in
\eqref{e1.13} holds even for the fixed Marcinkiewicz multiplier
$T_m$ with symbol $m$ defined in \eqref{e3.5}.
\item[\rm{(iii)}] For $p=\frac52$, Chen et al.\ \cite[Corollary 1.14]{ccdlou19} obtained
weighted estimates for the Walsh square function and Walsh Marcinkiewicz
multipliers with the powers $1$ and $\frac32$, respectively. However, by
Theorems \ref{th1.1} and \ref{th1.2}, we find that the corresponding
optimal powers in the Fourier setting are $\frac43$ and $\frac{11}6$, respectively,
even for the weak-type estimates.
\end{enumerate}
\end{remark}

The organization of this article is as follows. In Section \ref{s2}, we construct
$\omega_N$ and $f_N$ and prove Theorem \ref{th1.1}. In Section \ref{s3}, we
construct the multiplier and prove Theorem \ref{th1.2}.

Throughout this article, $\nn$ denotes the set of all positive integers.
We denote by $C$ a positive constant which is independent
of the main parameters, but may vary from line to line. The symbol $f\ls g$ means
that $f\le Cg$. If $f\ls g$ and $g\ls f$, then we write $f\sim g$. Unless otherwise
specified, the implicit constants may depend on $p$, but are independent of $N$.
We denote the inverse Fourier transform of $h$ by $h^\vee$.

\section{Proof of Theorem \ref{th1.1}}\label{s2}
\hskip\parindent
In this section, we first establish two estimates for the averages of a finite Riesz
product and the maximum of its partial products. We then use these estimates to
construct the weight needed in the proof of Theorem \ref{th1.1}.

In the proof of Theorem \ref{th1.1} and in the first part of the proof of
Theorem \ref{th1.2}, let $2\le p<\infty$ and let $N$ be a positive integer
divisible by $3$. For any $x\in\rr$, let $R_0(x):=1$ and
\begin{align}\label{e2.1}
R_s(x):=\prod_{i=1}^s
\left[1-\frac14 N^{\frac{2-p}{2(p-1)}}\sin\lf(2\pi 2^{N+3i}x\r)\right],
\qquad s\in\{1,\ldots,N\}.
\end{align}
Since $0<\frac14 N^{\frac{2-p}{2(p-1)}}\le\frac14$, it follows that
$R_s(x)>0$. For any integers $s$ and $t$ with $0\le s\le t\le N$,
we have
\begin{align}\label{e2.2}
\frac{R_t(x)}{R_s(x)}
=\prod_{i=s+1}^t
\left[1-\frac14 N^{\frac{2-p}{2(p-1)}}\sin\lf(2\pi 2^{N+3i}x\r)\right],
\end{align}
where the product is understood to be $1$ when $s=t$. If $s<N$, then
$R_t/R_s$ is periodic with period $2^{-N-3(s+1)}$.

\begin{lemma}\label{le2.1}
Let $s\in\{0,\ldots,N-1\}$ and $J$ be any interval of length
$2^{-N-3(s+1)}$. Then, for any $t\in\{s,\ldots,N\}$,
\begin{align}\label{e2.3}
\fint_J\frac{R_t(x)}{R_s(x)}\,dx=1
\quad\text{and}\quad
\fint_J\left[\frac{R_t(x)}{R_s(x)}\right]^2\,dx
=\left(1+\frac1{32}N^{\frac{2-p}{p-1}}\right)^{t-s}.
\end{align}
Moreover, there exists a positive constant $C$, independent of $p$, $N$,
$s$ and $J$, such that
\begin{align}\label{e2.4}
\fint_J\max_{s\le t\le N}\frac{R_t(x)}{R_s(x)}\,dx
\le C\left[1+(N-s)N^{\frac{2-p}{p-1}}\right].
\end{align}
\end{lemma}

\begin{proof}
Let $c_i\in\zz$ and $|c_i|\le2$ for any $i\in\{1,\ldots,N\}$.
If $r$ is the largest integer such that $c_r\ne0$, then
\begin{align}\label{e2.5}
\left|\sum_{i=1}^N c_i2^{N+3i}\right|
\ge 2^{N+3r}-2\sum_{i=1}^{r-1}2^{N+3i}
>\frac57\,2^{N+3r}.
\end{align}
From \eqref{e2.5} and the fact that $|J|=2^{-N-3(s+1)}$,
we deduce that, for any $c_i\in\{-2,-1,0,1,2\}$ and
$i\in\{s+1,\ldots,t\}$,
$$
\fint_J e^{2\pi {\rm i}x\sum_{i=s+1}^t c_i2^{N+3i}}\,dx
=\begin{cases}
1,& c_{s+1}=\cdots=c_t=0,\\
0,& \mbox{otherwise}.
\end{cases}
$$
By this and \eqref{e2.2}, we find that
\begin{align*}
\fint_J\frac{R_t(x)}{R_s(x)}\,dx
&=\fint_J\prod_{i=s+1}^t
\left[1-\frac14 N^{\frac{2-p}{2(p-1)}}
\sin\lf(2\pi 2^{N+3i}x\r)\right]\,dx\\
&=\prod_{i=s+1}^t\left\{\fint_J
\left[1-\frac14 N^{\frac{2-p}{2(p-1)}}
\sin\lf(2\pi 2^{N+3i}x\r)\right]\,dx\right\}
=1.
\end{align*}
Moreover, by $\sin^2 x=(1-\cos(2x))/2$, we obtain that
\begin{align*}
\fint_J\left[\frac{R_t(x)}{R_s(x)}\right]^2\,dx
&=\fint_J\prod_{i=s+1}^t
\left[1-\frac14 N^{\frac{2-p}{2(p-1)}}
\sin\lf(2\pi 2^{N+3i}x\r)\right]^2\,dx\\
&=\fint_J\prod_{i=s+1}^t
\left[1+\frac1{32}N^{\frac{2-p}{p-1}}
-\frac12 N^{\frac{2-p}{2(p-1)}}
\sin\lf(2\pi 2^{N+3i}x\r)\right.\\
&\hspace{2cm}\left.
-\frac1{32}N^{\frac{2-p}{p-1}}
\cos\lf(2\pi 2^{N+3i+1}x\r)\right]\,dx\\
&=\prod_{i=s+1}^t
\left(1+\frac1{32}N^{\frac{2-p}{p-1}}\right)
=\left(1+\frac1{32}N^{\frac{2-p}{p-1}}\right)^{t-s},
\end{align*}
which completes the proof of \eqref{e2.3}.

We next prove \eqref{e2.4}. By \eqref{e2.2} and the fact that
$\frac14 N^{\frac{2-p}{2(p-1)}}\le\frac14$, we obtain that, for any integers
$a$ and $t$ with $0\le a<t\le N$,
\begin{align}\label{e2.6}
\left\|\frac{d}{dx}\log\frac{R_t}{R_a}\right\|_{L^\infty}
&\le\frac{\frac\pi2 N^{\frac{2-p}{2(p-1)}}}
{1-\frac14 N^{\frac{2-p}{2(p-1)}}}\sum_{i=a+1}^t 2^{N+3i}
\ls N^{\frac{2-p}{2(p-1)}}2^{N+3t}.
\end{align}
For each $t\in\{s,\ldots,N-1\}$, partition $J$, up to its endpoints,
into half-open subintervals $Q$ of length $2^{-N-3(t+1)}$. From
\eqref{e2.6}, we deduce that, for any $s<t<N$,
$$
\sup_{x,y\in Q}\left|\log\frac{R_t(x)}{R_s(x)}
-\log\frac{R_t(y)}{R_s(y)}\right|
\ls N^{\frac{2-p}{2(p-1)}}2^{N+3t}|Q|
=\frac18 N^{\frac{2-p}{2(p-1)}}\le\frac18.
$$
Thus, for any $x,y\in Q$, $R_t(x)/R_s(x)\sim R_t(y)/R_s(y)$, with
the implicit constants independent of $p$, $s$, $t$ and $N$. When $t=s$,
both quotients are identically equal to one. Since $|Q|=2^{-N-3(t+1)}$,
it follows from \eqref{e2.3} that
$\fint_Q[R_N(y)/R_t(y)]\,dy=1$, which, together with the above estimate,
implies that, for any $x\in Q$,
\begin{align}\label{e2.7}
\fint_Q\frac{R_N(y)}{R_s(y)}\,dy
&=\fint_Q\frac{R_t(y)}{R_s(y)}\frac{R_N(y)}{R_t(y)}\,dy\notag\\
&\sim\frac{R_t(x)}{R_s(x)}\fint_Q\frac{R_N(y)}{R_t(y)}\,dy
=\frac{R_t(x)}{R_s(x)}.
\end{align}

Since each successive partition subdivides every interval into eight equal
subintervals, it follows that any two intervals in these partitions are
either disjoint or contained in one another. For any $\tau>0$, by
\eqref{e2.7}, we conclude that, up to a set of measure zero,
$$
\left\{x\in J:\ \max_{s\le t<N}\frac{R_t(x)}{R_s(x)}>\tau\right\}
\subset\bigcup_{Q\in\mathcal Q_\tau} Q,
$$
where $\mathcal Q_\tau$ denotes the family of all maximal intervals in
these partitions satisfying
$$
\fint_Q\frac{R_N(y)}{R_s(y)}\,dy>c\tau
$$
for some fixed positive constant $c$. By the pairwise disjointness of
these intervals and the Cauchy--Schwarz inequality, we obtain that
\begin{align*}
\sum_{Q\in\mathcal Q_\tau}|Q|
&\le\min\left\{\frac1{c\tau}\int_J\frac{R_N(x)}{R_s(x)}\,dx,\
\frac1{(c\tau)^2}\int_J\left[\frac{R_N(x)}{R_s(x)}\right]^2\,dx\right\}\\
&=|J|\min\left\{\frac1{c\tau},\
\frac1{(c\tau)^2}\left(1+\frac1{32}N^{\frac{2-p}{p-1}}\right)^{N-s}\right\},
\end{align*}
where the last equality follows from \eqref{e2.3}. From this and
Chebyshev's inequality applied to $R_N/R_s$, we infer that
\begin{align*}
\frac1{|J|}\left|\left\{x\in J:\
\max_{s\le t\le N}\frac{R_t(x)}{R_s(x)}>\tau\right\}\right|
\ls\min\left\{1,\frac1\tau,
\frac1{\tau^2}\left(1+\frac1{32}N^{\frac{2-p}{p-1}}\right)^{N-s}\right\}.
\end{align*}
Since $(1+\frac1{32}N^{\frac{2-p}{p-1}})^{N-s}\ge1$, it follows that
\begin{align*}
&\fint_J\max_{s\le t\le N}\frac{R_t(x)}{R_s(x)}\,dx\\
&\quad=\frac1{|J|}\int_0^\infty\left|\left\{x\in J:\
\max_{s\le t\le N}\frac{R_t(x)}{R_s(x)}>\tau\right\}\right|\,d\tau\\
&\quad\ls 1+\int_1^{(1+\frac1{32}N^{\frac{2-p}{p-1}})^{N-s}}\frac{d\tau}{\tau}
+\left(1+\frac1{32}N^{\frac{2-p}{p-1}}\right)^{N-s}
\int_{(1+\frac1{32}N^{\frac{2-p}{p-1}})^{N-s}}^\infty\frac{d\tau}{\tau^2}\\
&\quad=2+(N-s)\log\left(1+\frac1{32}N^{\frac{2-p}{p-1}}\right)
\ls 1+(N-s)N^{\frac{2-p}{p-1}},
\end{align*}
which completes the proof of Lemma \ref{le2.1}.
\end{proof}

We now introduce the weight used in the proofs of both theorems. For
any $x\in\rr\setminus\{0\}$, let
\begin{align}\label{e2.8}
\omega_N(x)&:=|x|^{-1+\frac1N}
\left[1+R_N(x)+N^{-\frac1{p-1}}\max_{0\le r\le N}R_r(x)\right]^{1-p}\notag\\
&=|x|^{-1+\frac1N}
\Bigg\{1+\prod_{i=1}^N
\left[1-\frac14 N^{\frac{2-p}{2(p-1)}}\sin\lf(2\pi 2^{N+3i}x\r)\right]\notag\\
&\quad+N^{-\frac1{p-1}}\max_{0\le r\le N}\prod_{i=1}^r
\left[1-\frac14 N^{\frac{2-p}{2(p-1)}}\sin\lf(2\pi 2^{N+3i}x\r)\right]\Bigg\}^{1-p}.
\end{align}
Here the product for $r=0$ is equal to one. The value of $\omega_N$ at the
origin is immaterial.

\begin{lemma}\label{le2.2}
Let $\omega_N$ be as in \eqref{e2.8}. Then, for any bounded interval $I$ of
positive length,
\begin{align}\label{e2.9}
\fint_I \left[1+R_N(y)+N^{-\frac1{p-1}}\max_{0\le r\le N}R_r(y)\right]\,dy
\ls N^{\frac1{p-1}}\inf_{x\in I}
\left[1+R_N(x)+N^{-\frac1{p-1}}\max_{0\le r\le N}R_r(x)\right].
\end{align}
If $0\in\overline I$, then
$$
\fint_I \left[1+R_N(y)+N^{-\frac1{p-1}}\max_{0\le r\le N}R_r(y)\right]\,dy\ls1.
$$
Moreover,
\begin{align}\label{e2.10}
[\omega_N]_{A_p}\sim N\quad\mbox{and}\quad
\int_0^{2^{-5N}}\omega_N(x)\,dx\sim N.
\end{align}
\end{lemma}

\begin{proof}
For any given $I$, let $s$ be the number of indices $i\in\{1,\ldots,N\}$
satisfying $2^{N+3i}|I|\le1$. By \eqref{e2.6}, we find that, for any
$x,y\in\overline I$ and $r\in\{0,\ldots,s\}$,
\begin{align}\label{e2.11}
R_r(y)\sim R_r(x).
\end{align}
If $s<N$, then $|I|>2^{-N-3(s+1)}$. Since $R_N/R_s$ and
$\max_{s\le t\le N}(R_t/R_s)$ are non-negative and periodic with period
$2^{-N-3(s+1)}$, it follows from Lemma \ref{le2.1} that
\begin{align*}
\fint_I\frac{R_N(y)}{R_s(y)}\,dy
&\le 2\cdot2^{N+3(s+1)}
\int_0^{2^{-N-3(s+1)}}\frac{R_N(y)}{R_s(y)}\,dy=2
\end{align*}
and
\begin{align*}
\fint_I\max_{s\le t\le N}\frac{R_t(y)}{R_s(y)}\,dy
&\ls 1+(N-s)N^{\frac{2-p}{p-1}}
\le1+N^{\frac1{p-1}}\ls N^{\frac1{p-1}}.
\end{align*}
When $s=N$, both integrands on the left-hand sides are identically equal
to one. From these estimates and \eqref{e2.11}, we deduce that, for any
$x\in\overline I$,
\begin{align*}
\fint_I R_N(y)\,dy
&=\fint_I R_s(y)\frac{R_N(y)}{R_s(y)}\,dy\ls R_s(x)
\end{align*}
and
\begin{align*}
\fint_I\max_{0\le r\le N}R_r(y)\,dy
&\le\fint_I\max_{0\le r\le s}R_r(y)\,dy
+\fint_I R_s(y)\max_{s\le t\le N}\frac{R_t(y)}{R_s(y)}\,dy\\
&\ls\max_{0\le r\le s}R_r(x)+N^{\frac1{p-1}}R_s(x),
\end{align*}
which further implies that
\begin{align}\label{e2.12}
\fint_I \left[1+R_N(y)+N^{-\frac1{p-1}}\max_{0\le r\le N}R_r(y)\right]\,dy
\ls1+R_s(x)+N^{-\frac1{p-1}}\max_{0\le r\le s}R_r(x).
\end{align}
By $R_s(x)\le\max_{0\le r\le N}R_r(x)$ and $N^{1/(p-1)}\ge1$, we obtain that
\eqref{e2.9}. If $0\in\overline I$, taking $x=0$ in \eqref{e2.12}
and using $R_r(0)=1$ for every $r\in\{0,\ldots,N\}$, we conclude
that the left-hand side of \eqref{e2.12} is bounded by a positive
constant independent of $I$ and $N$.

To show \eqref{e2.10}, we first observe that, for any $x\ne0$,
$$
[\omega_N(x)]^{-\frac1{p-1}}=|x|^{\frac{1-1/N}{p-1}}\left[1+R_N(x)+N^{-\frac1{p-1}}\max_{0\le r\le N}R_r(x)\right].
$$
We consider the following two cases.

\smallskip
\noindent{\it Case 1)} $\dist(I,0)>|I|$. In this case, for any $x,y\in I$,
$|x|\sim|y|$. By \eqref{e2.8} and \eqref{e2.9}, we conclude that
\begin{align*}
&\left(\fint_I \omega_N(y)\,dy\right)
\left\{\fint_I[\omega_N(y)]^{-\frac1{p-1}}\,dy\right\}^{p-1}\\
&\quad\ls\left\{\frac{\displaystyle\fint_I \left[1+R_N(y)+N^{-\frac1{p-1}}\max_{0\le r\le N}R_r(y)\right]\,dy}
{\displaystyle\inf_{x\in I}\left[1+R_N(x)+N^{-\frac1{p-1}}\max_{0\le r\le N}R_r(x)\right]}\right\}^{p-1}
\ls\left(N^{\frac1{p-1}}\right)^{p-1}=N.
\end{align*}

\noindent{\it Case 2)} $\dist(I,0)\le|I|$. In this case,
$I\subset[-2|I|,2|I|]$. Since the interval $[-2|I|,2|I|]$ contains
the origin and has length $4|I|$, it follows from \eqref{e2.8} and the
estimate for intervals containing the origin proved above that
\begin{align*}
\fint_I \omega_N(x)\,dx
&\le\frac1{|I|}\int_{-2|I|}^{2|I|}|x|^{-1+\frac1N}\,dx
=\frac{2N(2|I|)^{\frac1N}}{|I|}\ls N|I|^{-1+\frac1N}
\end{align*}
and
\begin{align*}
\fint_I[\omega_N(x)]^{-\frac1{p-1}}\,dx
&\le4(2|I|)^{\frac{1-1/N}{p-1}}\fint_{[-2|I|,2|I|]}
\left[1+R_N(x)+N^{-\frac1{p-1}}\max_{0\le r\le N}R_r(x)\right]\,dx\\
&\quad\ls |I|^{\frac{1-1/N}{p-1}}.
\end{align*}
Combining the estimates in both cases, we find that $[\omega_N]_{A_p}\ls N$.

On the other hand, by $2^{4N}\cdot2^{-5N}=2^{-N}$ and \eqref{e2.11} with
$I=(0,2^{-5N})$, we know that, for any $x\in(0,2^{-5N})$ and
$r\in\{0,\ldots,N\}$, $R_r(x)\sim R_r(0)=1$. This implies that
$\omega_N(x)\sim x^{-1+1/N}$ on $(0,2^{-5N})$, which further implies that
\begin{align*}
\int_0^{2^{-5N}}\omega_N(x)\,dx
&\sim\int_0^{2^{-5N}}x^{-1+\frac1N}\,dx=N(2^{-5N})^{\frac1N}=2^{-5}N
\end{align*}
and
\begin{align*}
&\left(2^{5N}\int_0^{2^{-5N}}\omega_N(x)\,dx\right)
\left\{2^{5N}\int_0^{2^{-5N}}[\omega_N(x)]^{-\frac1{p-1}}\,dx\right\}^{p-1}\\
&\quad\sim N\lf(2^{-5N}\r)^{-1+\frac1N}
\left[\frac{p-1}{p-1/N}\lf(2^{-5N}\r)^{\frac{1-1/N}{p-1}}\right]^{p-1}
=N\left(\frac{p-1}{p-1/N}\right)^{p-1}\sim N.
\end{align*}
This finishes the proof of Lemma \ref{le2.2}.
\end{proof}

For any $y\in\rr$, let
\begin{align}\label{e2.13}
g_N(y):=R_N(y)\sum_{k=1}^N2^k\mathbf{1}_{(2^{-k},2^{1-k})}(y)
\quad\mbox{and}\quad
f_N(y):=yR_N(y)\sum_{k=1}^N2^k\mathbf{1}_{(2^{-k},2^{1-k})}(y).
\end{align}
Observe that both $f_N$ and $g_N$ are bounded functions with compact support.
Since $2^{N+3}(2^{1-k}-2^{-k})=2^{N+3-k}$ is a positive integer for any
$k\in\{1,\ldots,N\}$, it follows from \eqref{e2.3} that
\begin{align}\label{e2.14}
2^k\int_{2^{-k}}^{2^{1-k}}R_N(y)\,dy=1
\quad\mbox{and}\quad
2^k\int_{2^{-k}}^{2^{1-k}}[R_N(y)]^2\,dy
=\left(1+\frac1{32}N^{\frac{2-p}{p-1}}\right)^N.
\end{align}
By $1\le2^ky\le2$ and $y^{-1+1/N}\le2^k$ for any
$y\in(2^{-k},2^{1-k})$, together with \eqref{e2.8} and \eqref{e2.14},
we obtain that
\begin{align}\label{e2.15}
\|f_N\|_{L^1}&\le2\sum_{k=1}^N\int_{2^{-k}}^{2^{1-k}}R_N(y)\,dy
=2\sum_{k=1}^N2^{-k}\le2
\end{align}
and
\begin{align}\label{e2.16}
\|f_N\|_{L^p_{\omega_N}}^p
&\le2^p\sum_{k=1}^N\int_{2^{-k}}^{2^{1-k}} R_N(y)
\left[\frac{R_N(y)}{1+R_N(y)+N^{-\frac1{p-1}}\max_{0\le r\le N}R_r(y)}
\right]^{p-1}y^{-1+\frac1N}\,dy\notag\\
&\le 2^p\sum_{k=1}^N2^k\int_{2^{-k}}^{2^{1-k}}R_N(y)\,dy
=2^pN.
\end{align}
Moreover, from \eqref{e2.13} and \eqref{e2.14}, we deduce that
\begin{align}\label{e2.17}
\|g_N\|_{L^2}^2
&=\sum_{k=1}^N2^{2k}\int_{2^{-k}}^{2^{1-k}}[R_N(y)]^2\,dy\notag\\
&=(2^{N+1}-2)\left(1+\frac1{32}N^{\frac{2-p}{p-1}}\right)^N
\le 2^{N+1}\left(\frac{33}{32}\right)^N.
\end{align}

For $j\in\zz$ and $x\in\rr$, let
\begin{align}\label{e2.18}
B_j(x):=\frac1\pi\int_\rr g_N(y)
\lf\{\sin\lf(2\pi 2^{j+1}(y-x)\r)-\sin\lf(2\pi 2^j(y-x)\r)\r\}\,dy.
\end{align}
By the fact that, for any $z\ne0$,
$$
(\mathbf{1}_{\Delta_j})^\vee(z)=
\frac{\sin(2\pi 2^{j+1}z)-\sin(2\pi 2^jz)}{\pi z}
$$
and $f_N(y)=(y-x)g_N(y)+xg_N(y)$, we find that
\begin{align}\label{e2.19}
S_{\Delta_j}f_N(x)=B_j(x)+xS_{\Delta_j}g_N(x).
\end{align}

\begin{lemma}\label{le2.3}
For any $i\in\{1,\ldots,N\}$ and $x\in\rr$,
\begin{align}\label{e2.20}
B_{N+3i}(x)=\frac{N^{\frac{p}{2(p-1)}}}{8\pi}\cos\lf(2\pi 2^{N+3i}x\r).
\end{align}
\end{lemma}

\begin{proof}
By \eqref{e2.1}, we know that each frequency of $R_N$ is of the form
$\sum_{\ell=1}^N\varepsilon_\ell 2^{N+3\ell}$, where
$\varepsilon_\ell\in\{-1,0,1\}$.
From \eqref{e2.5}, we deduce that, for any
$\varepsilon_\ell,\varepsilon'_\ell\in\{-1,0,1\}$,
$\ell\in\{1,\ldots,N\}$,
$$
\sum_{\ell=1}^N\varepsilon_\ell 2^{N+3\ell}
=\sum_{\ell=1}^N\varepsilon'_\ell 2^{N+3\ell}
\quad\Longleftrightarrow\quad
\varepsilon_\ell=\varepsilon'_\ell
\quad\mbox{for any }\ell\in\{1,\ldots,N\}.
$$
In particular, for any $i\in\{1,\ldots,N\}$, we have
$$
\sum_{\ell=1}^N\varepsilon_\ell 2^{N+3\ell}
=\pm2^{N+3i}
\quad\Longleftrightarrow\quad
\begin{cases}
\varepsilon_i=\pm1,\\
\varepsilon_\ell=0,\quad \ell\ne i.
\end{cases}
$$
This, together with \eqref{e2.1}, implies that
$$
\int_0^1 R_N(y)e^{\mp2\pi{\rm i}2^{N+3i}y}\,dy
=\pm\frac{{\rm i}}8N^{\frac{2-p}{2(p-1)}}.
$$

We next show that neither $2^{N+3i+1}$ nor $-2^{N+3i+1}$ is a frequency
of $R_N$. Indeed, if $r$ is the largest index satisfying
$\varepsilon_r\ne0$, then
\begin{align}\label{e2.21}
\frac67\,2^{N+3r}<
\left|\sum_{\ell=1}^N\varepsilon_\ell 2^{N+3\ell}\right|<
\frac87\,2^{N+3r}.
\end{align}
When $r\le i$, the right-hand side of \eqref{e2.21} is less than
$2^{N+3i+1}$; when $r>i$, the left-hand side is greater than $2^{N+3i+1}$.
Since $(2^{-k},2^{1-k})$ consists, up to its endpoints, of an integral
number of periods of length $2^{-N-3}$ for any $k\in\{1,\ldots,N\}$,
it follows from the orthogonality of the exponential functions that
\begin{align*}
2^k\int_{2^{-k}}^{2^{1-k}}R_N(y)\sin\lf(2\pi 2^{N+3i}(y-x)\r)\,dy
&=-\frac18 N^{\frac{2-p}{2(p-1)}}\cos\lf(2\pi 2^{N+3i}x\r)
\end{align*}
and
\begin{align*}
2^k\int_{2^{-k}}^{2^{1-k}}R_N(y)\sin\lf(2\pi 2^{N+3i+1}(y-x)\r)\,dy&=0.
\end{align*}
Summing over $k$ and using \eqref{e2.13} and \eqref{e2.18}, we conclude that
$$
B_{N+3i}(x)
=\frac1{8\pi}\sum_{k=1}^N N^{\frac{2-p}{2(p-1)}}\cos\lf(2\pi 2^{N+3i}x\r)
=\frac{N^{\frac{p}{2(p-1)}}}{8\pi}\cos\lf(2\pi 2^{N+3i}x\r),
$$
which proves \eqref{e2.20}.
This finishes the proof of Lemma \ref{le2.3}.
\end{proof}

To estimate the second term on the right-hand side of \eqref{e2.19} for both
$S$ and the multiplier to be considered in Section \ref{s3}, let
\begin{align}\label{e2.22}
m_0(\xi):=\sum_{j=1}^\infty\mathbf{1}_{\Delta_{3j}}(\xi),\qquad \xi\in\rr.
\end{align}
Here $T_{m_0}$ is defined on $L^2$ via the Fourier transform.
Since $x^2\omega_N(x)\le x^{1+1/N}\le 2^{-5N}$ for any $x\in(0,2^{-5N})$,
it follows from Plancherel's theorem and \eqref{e2.17} that
\begin{align*}
&\omega_N\left(\left\{x\in\lf(0,2^{-5N}\r):\
x\left[Sg_N(x)+|T_{m_0}g_N(x)|\right]>1\right\}\right)\\
&\quad\le2\int_0^{2^{-5N}}x^2
\left\{[Sg_N(x)]^2+|T_{m_0}g_N(x)|^2\right\}\omega_N(x)\,dx\\
&\quad\le4\cdot2^{-5N}\|g_N\|_{L^2}^2
\le8\cdot2^{-4N}\left(\frac{33}{32}\right)^N.
\end{align*}
This, combined with \eqref{e2.10}, implies that, for all sufficiently large $N$,
\begin{align}\label{e2.23}
\omega_N\left(\left\{x\in\lf(0,2^{-5N}\r):\
x\left[Sg_N(x)+|T_{m_0}g_N(x)|\right]\le1\right\}\right)\sim N.
\end{align}

Now we prove Theorem~\ref{th1.1} by using
Lemmas~\ref{le2.2} and~\ref{le2.3}, \eqref{e2.16} and \eqref{e2.23}.
\begin{proof}[Proof of Theorem \ref{th1.1}]
By \cite[Theorem 1.1]{l19} and the fact that
$\|h\|_{L^{p,\infty}_\omega}\le\|h\|_{L^p_\omega}$, to complete the proof of
Theorem \ref{th1.1}, it suffices to show \eqref{e1.9} for any $2\le p<\infty$.
For any $x\in(0,2^{-5N})$ and $i\in\{1,\ldots,N\}$, we have
$0<2^{N+3i}x\le2^{4N}\cdot2^{-5N}=2^{-N}$. From Lemma \ref{le2.3}, we infer that
\begin{align}\label{e2.24}
B_{N+3i}(x)=\frac{N^{\frac{p}{2(p-1)}}}{8\pi}\cos\lf(2\pi 2^{N+3i}x\r)
\ge\frac{N^{\frac{p}{2(p-1)}}}{16\pi}.
\end{align}
By \eqref{e2.19}, \eqref{e2.24} and the triangle inequality in $\ell^2$,
we conclude that, for almost every $x\in(0,2^{-5N})$ satisfying
$x[Sg_N(x)+|T_{m_0}g_N(x)|]\le1$,
\begin{align*}
Sf_N(x)
&\ge\left[\sum_{i=1}^N\lf|B_{N+3i}(x)\r|^2\right]^{\frac12}
-x\left[\sum_{i=1}^N\lf|S_{\Delta_{N+3i}}g_N(x)\r|^2\right]^{\frac12}\\
&\ge\sqrt{N}\,\frac{N^{\frac{p}{2(p-1)}}}{16\pi}-1
=\frac{N^{1+\frac1{2(p-1)}}}{16\pi}-1
\gtrsim N^{1+\frac1{2(p-1)}}.
\end{align*}
This, together with \eqref{e2.23} and \eqref{e2.16}, implies that
\begin{align*}
\|Sf_N\|_{L^{p,\infty}_{\omega_N}}
&\gtrsim N^{1+\frac1{2(p-1)}} N^{1/p}
\gtrsim N^{1+\frac1{2(p-1)}}\|f_N\|_{L^p_{\omega_N}}\\
&\sim [\omega_N]_{A_p}^{\frac12\frac1{p-1}+1}\|f_N\|_{L^p_{\omega_N}},
\end{align*}
where we used \eqref{e2.10} in the last step. This proves \eqref{e1.9}
and completes the proof of Theorem~\ref{th1.1}.
\end{proof}


\section{Proof of Theorem \ref{th1.2}}\label{s3}
\hskip\parindent
In this section, we give the proof of Theorem \ref{th1.2}.
Since $N$ is a positive integer divisible by $3$, it follows that
$$
\lf\{3j:\ j=N/3+1,\ldots,4N/3\r\}=\{N+3,N+6,\ldots,4N\}.
$$
In order to use the same symbol $m_0$ in \eqref{e2.22} for all such $N$, we
need the following estimates for $B_{3j}$ when $3j\le N$ or $3j>4N$.

\begin{lemma}\label{le3.1}
Let $B_j$ be as in \eqref{e2.18}. Then, for any $x\in(0,2^{-5N})$,
\begin{align}\label{e3.1}
\sum_{j=1}^{N/3}\lf|B_{3j}(x)\r|\ls N
\quad\mbox{and}\quad B_{3j}(x)=0\quad\mbox{for any }j\in\nn\mbox{ with }3j>4N.
\end{align}
\end{lemma}

\begin{proof}
By \eqref{e2.13} and \eqref{e2.18}, we find that, for any $j\in\nn$,
\begin{align}\label{e3.2}
B_{3j}(x)&=\frac1\pi\sum_{k=1}^N 2^k\int_{2^{-k}}^{2^{1-k}} R_N(y)
\sin\lf(2\pi 2^{3j+1}(y-x)\r)\,dy\notag\\
&\quad-\frac1\pi\sum_{k=1}^N 2^k\int_{2^{-k}}^{2^{1-k}} R_N(y)
\sin\lf(2\pi 2^{3j}(y-x)\r)\,dy.
\end{align}

We first consider the case $3j\le N$. If $k\le 3j\le N$, then, for any $\ell\in\{0,1\}$ and any
frequency $\xi$ of $R_N$, by \eqref{e2.1} and \eqref{e2.21},
we find that
$\xi=0$ or $|\xi|>\frac67\,2^{N+3}>2^{N+1}\ge2^{3j+\ell}>0$,
which, together with
$2^{-k}\xi\in\zz$ and $2^{3j+\ell-k}\in\nn$,
implies that
$2^{-k}(\xi\pm2^{3j+\ell})\in\zz\setminus\{0\}$.
By this, we obtain that
\begin{align*}
2^k\int_{2^{-k}}^{2^{1-k}}
e^{2\pi{\rm i}(\xi\pm2^{3j+\ell})y}\,dy
&=\int_1^2
e^{2\pi{\rm i}2^{-k}(\xi\pm2^{3j+\ell})y}\,dy
=0,
\end{align*}
which further implies that
$$
2^k\int_{2^{-k}}^{2^{1-k}}R_N(y)
\sin\lf(2\pi 2^{3j+\ell}(y-x)\r)\,dy=0.
$$

If $k>3j$, then, for any $x\in(0,2^{-5N})$ and $y\in(2^{-k},2^{1-k})$,
$0<y-x\le2^{1-k}$. From $|\sin t|\le|t|$ for any $t\in\rr$ and \eqref{e2.14},
we deduce that, for any $\ell\in\{0,1\}$,
$$
2^k\lf|\int_{2^{-k}}^{2^{1-k}} R_N(y)\sin\lf(2\pi 2^{3j+\ell}(y-x)\r)\,dy\r|
\ls 2^{3j-k}\,2^k\int_{2^{-k}}^{2^{1-k}}R_N(y)\,dy=2^{3j-k},
$$
which, together with \eqref{e3.2}, implies that
$$
\sum_{j=1}^{N/3}\lf|B_{3j}(x)\r|
\ls\sum_{j=1}^{N/3}\sum_{k=3j+1}^N 2^{3j-k}\ls N.
$$

We next consider the case $3j>4N$. If $3j>4N$, then, for any $\ell\in\{0,1\}$ and any frequency
$\xi$ of $R_N$, we have
$$
|\xi|\le\sum_{i=1}^N2^{N+3i}
<\frac87\,2^{4N}<2^{4N+3}\le2^{3j+\ell}.
$$
Moreover, for any $k\in\{1,\ldots,N\}$,
$$
2^{-k}\lf(\xi\pm2^{3j+\ell}\r)
=\sum_{i=1}^N\varepsilon_i2^{N+3i-k}
\pm2^{3j+\ell-k}\in\zz\setminus\{0\}.
$$
From this, we deduce that
\begin{align*}
2^k\int_{2^{-k}}^{2^{1-k}}
e^{2\pi{\rm i}(\xi\pm2^{3j+\ell})y}\,dy
=\int_1^2e^{2\pi{\rm i}2^{-k}(\xi\pm2^{3j+\ell})y}\,dy
=0,
\end{align*}
which further implies that
$$
2^k\int_{2^{-k}}^{2^{1-k}}R_N(y)
\sin\lf(2\pi 2^{3j+\ell}(y-x)\r)\,dy=0.
$$
By this and \eqref{e3.2}, we conclude that $B_{3j}(x)=0$,
which completes the proof of Lemma~\ref{le3.1}.
\end{proof}

Now we prove Theorem~\ref{th1.2} by using
\eqref{e2.23}, \eqref{e2.24}, and Lemma~\ref{le3.1}.
\begin{proof}[Proof of Theorem \ref{th1.2}]
We first establish a lower bound for $T_{m_0}$. By \eqref{e2.19} and
Lemma \ref{le3.1}, we find that, for any $M\in\nn$ with $3M\ge4N$ and
any $x\in(0,2^{-5N})$,
\begin{align}\label{e3.3}
\sum_{j=1}^M\lf[S_{\Delta_{3j}}f_N(x)-xS_{\Delta_{3j}}g_N(x)\r]
=\sum_{j=1}^{N/3} B_{3j}(x)+\sum_{i=1}^N B_{N+3i}(x).
\end{align}
Observe that the right-hand side of \eqref{e3.3} is independent of $M$. By
Plancherel's theorem and the dominated convergence theorem, we know that, for any $h\in L^2$,
\begin{align*}
\lim_{M\to\infty}\lf\|\sum_{j=1}^M S_{\Delta_{3j}}h-T_{m_0}h\r\|_{L^2}^2
&=\lim_{M\to\infty}\int_{\rr}\lf|\sum_{j=1}^M\mathbf{1}_{\Delta_{3j}}(\xi)-m_0(\xi)\r|^2
\lf|\hat h(\xi)\r|^2\,d\xi=0.
\end{align*}
Since $x$ is bounded on $(0,2^{-5N})$, it follows that we can pass to the limit in
\eqref{e3.3} in $L^2((0,2^{-5N}))$. The resulting identity holds almost everywhere
on $(0,2^{-5N})$ and thus also $\omega_N(x)\,dx$-almost everywhere.
From this, \eqref{e2.24} and Lemma~\ref{le3.1}, we infer that, for almost
every $x\in(0,2^{-5N})$
satisfying $x[Sg_N(x)+|T_{m_0}g_N(x)|]\le1$,
\begin{align}\label{e3.4}
\lf|T_{m_0} f_N(x)\r|
&\ge\sum_{i=1}^N B_{N+3i}(x)-
\sum_{j=1}^{N/3}\lf|B_{3j}(x)\r|-x\lf|T_{m_0} g_N(x)\r|\notag\\
&\ge N\frac{N^{\frac{p}{2(p-1)}}}{16\pi}-CN-1\notag\\
&=\frac{N^{\frac32+\frac1{2(p-1)}}}{16\pi}-CN-1
\gtrsim N^{\frac32+\frac1{2(p-1)}},
\end{align}
where, in the last inequality, we used the fact that $N$ is sufficiently large.

We now construct a fixed smooth symbol. Choose a non-decreasing function
$\eta\in C^\infty(\rr)$ such that $\eta(t)=0$ for $t\le-1$ and $\eta(t)=1$ for $t\ge1$.
For any $\xi\in\rr$, let
\begin{align}\label{e3.5}
m(\xi):=\sum_{j=1}^\infty\lf[
\eta\lf(\frac{|\xi|-2^{3j}}{2^{-3j-5}}\r)
-\eta\lf(\frac{|\xi|-2^{3j+1}}{2^{-3j-6}}\r)\r].
\end{align}
Since the summands in \eqref{e3.5} have pairwise disjoint supports and the sum is
locally finite and vanishes near the origin, it follows that $m$ is a real-valued
even function in $C^\infty(\rr)$ and \mbox{$0\le m\le1$}.

\goodbreak
On each component of $\Delta_k$, $k\in\zz$, the function $m$ varies only near
the two endpoints and is monotone in each of these two neighborhoods.
Moreover, $m(\xi)=m_0(\xi)$ whenever
$||\xi|-2^k|>2^{-k-5}$ for every $k\in\nn$. Thus, we have
\begin{align}\label{e3.6}
\sup_{k\in\zz}\int_{\Delta_k}|m'(t)|\,dt\le4 \quad\mbox{and}\quad
\|m-m_0\|_{L^1}\le4\sum_{k=1}^\infty 2^{-k-5}=\frac18.
\end{align}
We point out that the smoothness of $m$ in \eqref{e3.5} does not entail
the Mihlin condition. Indeed, for any $j\in\nn$, the function $m$ increases
from $0$ to $1$ on $[2^{3j}-2^{-3j-5},2^{3j}+2^{-3j-5}]$. By the mean value
theorem, we find a point $\xi_j$ in this interval such that
$$
\lf|\xi_j m'(\xi_j)\r|\ge\frac{2^{3j}-2^{-3j-5}}{2^{-3j-4}}\to\infty
\quad\mbox{as }j\to\infty.
$$
From the Fourier inversion formula, \eqref{e3.6} and \eqref{e2.15}, we deduce that
\begin{align*}
\lf\|T_m f_N-T_{m_0} f_N\r\|_{L^\infty}
&\le\|m-m_0\|_{L^1}\|\hat f_N\|_{L^\infty}
\le8\sum_{j=1}^\infty 2^{-j-5}=\frac14.
\end{align*}
This, combined with \eqref{e3.4}, implies that $|T_m f_N(x)|\gtrsim N^{\frac32+\frac1{2(p-1)}}$
for almost every $x\in(0,2^{-5N})$
satisfying $x[Sg_N(x)+|T_{m_0}g_N(x)|]\le1$. From \eqref{e2.23} and \eqref{e2.16}, we further deduce that
\begin{align*}
\lf\|T_m f_N\r\|_{L^{p,\infty}_{\omega_N}}
&\gtrsim N^{\frac32+\frac1{2(p-1)}}\,N^{1/p}
\gtrsim N^{\frac32+\frac1{2(p-1)}}\|f_N\|_{L^p_{\omega_N}}
\sim [\omega_N]_{A_p}^{\frac{p'}2+1}\|f_N\|_{L^p_{\omega_N}},
\end{align*}
where we used \eqref{e2.10} and $\frac32+\frac1{2(p-1)}=\frac{p'}2+1$.
This proves \eqref{e1.11}, which, together with \eqref{e1.6}, implies
\eqref{e1.10} for $2\le p<\infty$.

We next establish the strong-type lower bound for $1<p<2$.
Since $\frac{2-p'}{2(p'-1)}=\frac{p-2}2$ and
$\frac1{p'-1}=p-1$,
it follows from \eqref{e2.8} with $p$ replaced by $p'$
that, for any $x\ne0$, we may define the weight
\begin{align*}
v_N(x)&:=|x|^{-1+\frac1N}
\Bigg\{1+\prod_{i=1}^N
\left[1-\frac14 N^{\frac{p-2}2}\sin\lf(2\pi 2^{N+3i}x\r)\right]\\
&\quad +N^{1-p}\max_{0\le r\le N}\prod_{i=1}^r
\left[1-\frac14 N^{\frac{p-2}2}\sin\lf(2\pi 2^{N+3i}x\r)\right]\Bigg\}^{-\frac1{p-1}}.
\end{align*}
By the definition of the $A_p$ characteristic and \eqref{e2.10}, we know that
$$
\lf(v_N^{1-p}\r)^{-\frac1{p-1}}=v_N \quad\mbox{and}\quad
\lf[v_N^{1-p}\r]_{A_p}=[v_N]_{A_{p'}}^{p-1}\sim N^{p-1}.
$$
Since $m$ is real-valued, it follows from Plancherel's theorem that, for any
$h_1,h_2\in C_c^\infty(\rr)$,
$$
\int_{\rr} T_m h_1(x)\overline{h_2(x)}\,dx
=\int_{\rr} h_1(x)\overline{T_m h_2(x)}\,dx.
$$
By density and the duality between $L^p_{v_N^{1-p}}$ and $L^{p'}_{v_N}$
under the above pairing, we find that
\begin{align*}
\|T_m\|_{L^p_{v_N^{1-p}}\to L^p_{v_N^{1-p}}}
=\|T_m\|_{L^{p'}_{v_N}\to L^{p'}_{v_N}}
&\gtrsim [v_N]_{A_{p'}}^{\frac p2+1}
=\lf[v_N^{1-p}\r]_{A_p}^{\frac12+\frac3{2(p-1)}},
\end{align*}
where we used \eqref{e1.11} with $p$ replaced by $p'$ and the fact that
$\|h\|_{L^{p',\infty}_{v_N}}\le\|h\|_{L^{p'}_{v_N}}$.
Since $1<p<2$, it follows that
$$
\frac12+\frac3{2(p-1)}=\frac{p'}2+\max\left(1,\frac1{p-1}\right).
$$
This, combined with \eqref{e1.6} and the above lower bound, implies
\eqref{e1.10} for $1<p<2$.

It remains to prove \eqref{e1.12}. For the upper bound in
\eqref{e1.12}, by Theorem~1.4 of Tao and Wright \cite{tw01}
and the discussion following it, we find that, for any
$q\in(1,\infty)$,
$$
\|T_m\|_{L^q\to L^q}\ls\max\left(q,q'\right)^{3/2},
$$
where the implicit constant is independent of $q$.
We omit the details here.

Next, we prove the lower bound in \eqref{e1.12} for the symbol
$m$ defined in \eqref{e3.5}, with constants independent of
$q$ and $N$. For any sufficiently large $q$, we choose
$N:=3\lceil q/3\rceil$, where $\lceil\frac q3\rceil
:=\min\{k\in\zz:\ k\ge\frac q3\}$, and use the same frequencies
$2^{N+3\ell}$, $\ell\in\{1,\ldots,N\}$, as in \eqref{e2.1}. In place of $R_N$,
we take the imaginary part of a complex Riesz product, namely,
\begin{align}\label{e3.7}
H_N(y):=\operatorname{Im}\prod_{\ell=1}^N
\lf[1-\frac{\mathrm i}{\sqrt N}\sin\lf(2\pi 2^{N+3\ell} y\r)\r],
\qquad \mathrm i^2=-1.
\end{align}
The advantage of this choice is that the linear sine terms are retained while
the product is uniformly bounded. Indeed, for any $y\in\rr$,
\begin{align*}
|H_N(y)|^2\le\prod_{\ell=1}^N
\lf[1+\frac1N\sin^2\lf(2\pi 2^{N+3\ell} y\r)\r]
\le\lf(1+\frac1N\r)^N\le e.
\end{align*}
Let
$$
\widetilde g_N(y):=H_N(y)\sum_{k=1}^N2^k\mathbf{1}_{(2^{-k},2^{1-k})}(y)
\quad\mbox{and}\quad
\widetilde f_N(y):=yH_N(y)\sum_{k=1}^N2^k\mathbf{1}_{(2^{-k},2^{1-k})}(y).
$$
By $1\le 2^k y\le2$ for any
$y\in (2^{-k},2^{1-k})$ and the pairwise disjointness of the intervals $(2^{-k},2^{1-k})$, we know that
\begin{align}\label{e3.8}
\max\lf(\|\widetilde f_N\|_{L^1},\|\widetilde f_N\|_{L^q}\r)
\le2\sqrt e \quad\mbox{and}\quad
\|\widetilde g_N\|_{L^2}^2\le e\sum_{k=1}^N 2^k\le e\,2^{N+1}.
\end{align}

For any $j\in\zz$ and $x\in\rr$, let
$$
\widetilde B_j(x):=\frac1\pi\int_{\rr}\widetilde g_N(y)
\left\{\sin\lf(2\pi 2^{j+1}(y-x)\r)-\sin\lf(2\pi 2^j(y-x)\r)\right\}\,dy.
$$
By \eqref{e2.5}, \eqref{e2.21} and the fact that $3\mid N$,
we find that, for any $j\in\nn$, $\ell\in\{0,1\}$ and
$\varepsilon_r\in\{-1,0,1\}$, $r\in\{1,\ldots,N\}$,
$$
\sum_{r=1}^N\varepsilon_r2^{N+3r}=\pm2^{3j+\ell}
\quad\Longleftrightarrow\quad
\begin{cases}
3j=N+3i,\quad \ell=0,\\
\varepsilon_i=\pm1,\\
\varepsilon_r=0,\quad r\ne i,
\end{cases}
$$
for some $i\in\{1,\ldots,N\}$. From this and \eqref{e3.7},
we deduce that, for any $k\in\{1,\ldots,N\}$ with $k\le3j$,
\begin{align*}
2^k\int_{2^{-k}}^{2^{1-k}}
H_N(y)e^{\pm2\pi{\rm i}2^{3j+\ell}y}\,dy
=
\begin{cases}
\displaystyle\mp\frac{{\rm i}}{2\sqrt N},
& N<3j\le4N,\quad \ell=0,\\
0,&\mbox{otherwise},
\end{cases}
\end{align*}
which further implies that
\begin{align*}
&2^k\int_{2^{-k}}^{2^{1-k}}
H_N(y)\sin\lf(2\pi 2^{3j+\ell}(y-x)\r)\,dy\\
&\quad=
\begin{cases}
\displaystyle-\frac1{2\sqrt N}\cos\lf(2\pi 2^{3j}x\r),
& N<3j\le4N,\ \ \ell=0,\\
0,&\mbox{otherwise}.
\end{cases}
\end{align*}
By this, we conclude that, for any $x\in(0,2^{-5N})$ and
$i\in\{1,\ldots,N\}$,
\begin{align}\label{e3.9}
\widetilde B_{N+3i}(x)
&=\frac1\pi\sum_{k=1}^N\frac1{2\sqrt N}
\cos\lf(2\pi 2^{N+3i}x\r)\notag\\
&=\frac{\sqrt N}{2\pi}\cos\lf(2\pi 2^{N+3i}x\r)
\ge\frac{\sqrt N}{4\pi}.
\end{align}
For $3j<k$, by $|H_N(y)|\le\sqrt e$, we know that, for any $x\in(0,2^{-5N})$
and $\ell\in\{0,1\}$,
$$
2^k\lf|\int_{2^{-k}}^{2^{1-k}} H_N(y)\sin\lf(2\pi 2^{3j+\ell}(y-x)\r)\,dy\r|
\ls 2^{3j-k}\,2^k\int_{2^{-k}}^{2^{1-k}}|H_N(y)|\,dy
\ls 2^{3j-k}.
$$
Thus, for any $x\in(0,2^{-5N})$, we have
$$
\sum_{j=1}^{N/3}|\widetilde B_{3j}(x)|\ls N
\quad\mbox{and}\quad \widetilde B_{3j}(x)=0
\quad\mbox{for any }j\in\nn\mbox{ with }3j>4N.
$$
By \eqref{e3.3} with $f_N$, $g_N$ and $B_j$ replaced by $\widetilde f_N$,
$\widetilde g_N$ and $\widetilde B_j$, respectively, and by passing to the limit
in $L^2((0,2^{-5N}))$ as before, we conclude that, for almost every $x\in(0,2^{-5N})$,
\begin{align*}
\lf|T_{m_0} \widetilde f_N(x)\r|
\ge \frac{N^{3/2}}{4\pi}-CN-x\lf|T_{m_0} \widetilde g_N(x)\r|.
\end{align*}

From Plancherel's theorem and \eqref{e3.8}, we infer that
$$
\lf|\lf\{x\in\lf(0,2^{-5N}\r):\ x\lf|T_{m_0}\widetilde g_N(x)\r|>1\r\}\r|
\le2^{-10N}\lf\|\widetilde g_N\r\|_{L^2}^2\le 2e\,2^{-9N},
$$
which further implies that
$$
\lf|\lf\{x\in\lf(0,2^{-5N}\r):\ x\lf|T_{m_0}\widetilde g_N(x)\r|\le1\r\}\r|
\ge2^{-5N}-2e\,2^{-9N}\ge2^{-5N-1}.
$$
Since $\|m-m_0\|_{L^1}\le1/8$, it follows from \eqref{e3.8} that
$\|(T_m-T_{m_0})\widetilde f_N\|_{L^\infty}\le\sqrt e/4$.
Thus, for almost every $x\in(0,2^{-5N})$ satisfying
$x|T_{m_0}\widetilde g_N(x)|\le1$, we have
$$
\lf|T_m\widetilde f_N(x)\r|\ge\frac{N^{3/2}}{4\pi}-CN-1-\frac{\sqrt e}4
\gtrsim N^{3/2}.
$$
Combining these estimates, we obtain that
\begin{align*}
\|T_m\|_{L^q\to L^q}
\ge\frac{\|T_m \widetilde f_N\|_{L^q}}{\|\widetilde f_N\|_{L^q}}
\gtrsim N^{3/2}2^{-(5N+1)/q}\gtrsim q^{3/2},
\end{align*}
where we used $q\le N<q+3$. Finally, by the self-adjointness of $T_m$ on
$L^2$ and duality, we know that
$\|T_m\|_{L^q\to L^q}=\|T_m\|_{L^{q'}\to L^{q'}}$.
This proves \eqref{e1.12} also as $q\to1^+$ and finishes the proof of
Theorem \ref{th1.2}.
\end{proof}

\smallskip

{\bf Acknowledgements.}
The authors acknowledge the use of generative AI tools to develop part of the mathematical arguments in this article.


\bigskip

\noindent Xiong Liu: School of Mathematics and Physics,
Lanzhou Jiaotong University, Lanzhou 730070, P. R. China

\medskip

\noindent
Wenhua Wang, School of Mathematical Sciences, Nankai University,
Tianjin 300071, P. R. China

\medskip

\smallskip

\noindent{E-mails}:\\
\texttt{liuxiong@lzjtu.edu.cn} (Xiong Liu)  \\
\texttt{whwangmath@whu.edu.cn} (Wenhua Wang)
\bigskip \medskip

\end{document}